\documentclass{amsart}

\usepackage{amssymb}
\usepackage{microtype} 

\usepackage[bookmarksnumbered, bookmarksopen, 
colorlinks,citecolor=blue,linkcolor=blue,backref]{hyperref}

\newtheorem{theorem}{Theorem}[section]
\newtheorem{proposition}[theorem]{Proposition}
\newtheorem{lemma}[theorem]{Lemma}
\newtheorem{corollary}[theorem]{Corollary}

\theoremstyle{definition}
\newtheorem{remark}[theorem]{Remark}
\newtheorem{example}[theorem]{Example}

\newcommand{\Z}{\mathbb Z}
\newcommand{\Q}{\mathbb Q}
\newcommand{\CP}{\mathbb CP}
\makeatletter
\@ifundefined{subjclassname@2020}{\@namedef{subjclassname@2020}{2020 Mathematics Subject Classification}}{}
\makeatother
\hypersetup{pdfauthor={Ruizhi Huang, Pengcheng Li, Jie Wu, Juxin Yang},
pdftitle={Counterexamples to the Barratt conjecture at every prime}}

\begin{document}

\title[The Barratt conjecture at every prime]
{Counterexamples to the Barratt conjecture at~every~prime}

\author{Ruizhi Huang} 
\address{State Key Laboratory of Mathematical Sciences \& Institute of Mathematics, Academy of Mathematics and Systems Science, Chinese Academy of Sciences, Beijing 100190, China
	\newline
	\indent School of Mathematical Sciences, University of Chinese Academy of Sciences, Beijing 100049, China} 
\email{huangrz@amss.ac.cn} 
   \urladdr{https://sites.google.com/site/hrzsea/}

\author{Pengcheng Li}
\address{Department of Mathematics, School of Sciences, Great Bay University, Dongguan 523000, China}
\email{lipcaty@gbu.edu.cn}

\author{Jie Wu}
\address{Beijing Institute of Mathematical Sciences and Applications, No. 544 Hefangkou Village, Huaibei Town, Huairou District, Beijing 101408, China}
\email{wujie@bimsa.cn}

\author{Juxin Yang}
\address{School of Mathematical Sciences, Dalian University of Technology, No. 2 Linggong Road, Ganjingzi District, Dalian, Liaoning 116024, China
    \newline
    \indent Department of Mathematics, Stockholm University, SE-106 91 Stockholm, Sweden}
\email{juxinyanghomotopy@gmail.com}

\dedicatory{In memory of Frederick Ronald Cohen (1945--2022)}
\date{}

\begin{abstract}
We disprove the Barratt conjecture at every prime $p$.
For each $r\geq11$ we give a four-cell double suspension $X$
such that $\mathrm{id}_X$ has order $p^r$ and
$p^{r+1}\pi_k(X)\ne0$ for infinitely many $k$.
For $r\geq16$ we take the smash product of the Moore space
$P^4(p^r)$ with a Thom space over $S^{2p-2}$. For each $a\geq1$
both $\pi_k(X)$ and the cokernel of suspension contain an element
of order $p^a$ for infinitely many $k$.
\end{abstract}

\maketitle

\section{Introduction}

Let $X=\Sigma^2 Z$ for a connected based CW complex $Z$. Suppose
that the identity $\mathrm{id}_X$ satisfies $p^r\mathrm{id}_X=0$
under suspension addition, where $p$ is prime and $r\geq1$.
For every suspension $\alpha:S^k\to X$ we have
$p^r\alpha=(p^r\mathrm{id}_X)\circ\alpha=0$
\cite[Lemma~2.1]{Ba60}. How large can the orders of elements
outside the image of suspension be?

In 1960 Barratt obtained bounds depending on dimension
\cite[Theorems~2.2 and~2.3]{Ba60}. For double suspensions Barratt
asked whether a single bound would suffice in all dimensions
\cite[p.~1]{CMN79}. In their report for the 1978 Aarhus symposium,
Cohen, Moore and Neisendorfer recorded a more precise conjecture
of Barratt \cite[Section~5(d)]{CMN79}.

\medskip
\noindent\textbf{Barratt conjecture.}
\emph{If $p^r\mathrm{id}_X=0$, then $p^{r+1}\pi_k(X)=0$ for every $k$.}
\medskip

In the notes for his 1985 course in Seattle, Cohen recorded the
strong form of Barratt's conjecture \cite[p.~51]{Co87}. One asks
whether the $p^{r+1}$-st power map on $\Omega^2 X$ is null homotopic.
For odd primes see also \cite[Conjecture~1.10]{Hu84}.

More generally, for a map $f:X\to Y$ of order $p^r$, one asks
whether $p^{r+1}$ annihilates the image of $f_*$ on homotopy groups,
or even whether the composite of $\Omega^2 f$ with the $p^{r+1}$-st
power map on $\Omega^2Y$ is null homotopic
\cite[pp.~2231--2232]{GW06}, \cite{Toda}.
Cohen studied the order of $\Omega^2 f$ for maps
$f:\bigvee_I S^n\to Y$ of $2$-power order \cite[Section~13]{Co87}.

Let $P^m(p^r)=S^{m-1}\cup_{p^r}e^m$. For $m\geq4$, Cohen, Moore
and Neisendorfer proposed the strong form for $P^m(p^r)$ at odd
primes \cite[after Theorem~14]{CMN79}. Neisendorfer proved the
strong form for $p\geq5$ \cite[Theorem~0.1]{Ne87},
\cite[Corollary~5.6]{NeOdd}. At two, Theriault proved that
$P^m(2^r)$ has homotopy exponent $2^{r+1}$ for $m\geq4$ and
$r\geq6$ \cite[Theorem~1.1]{Th08}.

According to Selick \cite{Sel22}, Cohen later doubted the general
conjecture but still expected the bound to hold for
$P^m(p^r)\wedge Y$. We give counterexamples with $m=4$ and
$Y$ a two-cell Thom space.

Let $d=2(p-1)$. Choose a complex vector bundle $\xi_p$ of rank
$p-1$ over $S^d$ such that $[\xi_p]-(p-1)$ generates
$\widetilde K(S^d)$, and let $W_p$ be the Thom space of $\xi_p$.
Write $E$ for the suspension homomorphism.

\begin{theorem}\label{thm:main}
Let $p$ be a prime and let $r$ be an integer in the indicated range.
\[
\begin{array}{c|cccc}
p&2&3&5&\geq7\\ \hline
r&\geq16&\geq11&\geq9&\geq8
\end{array}
\]
For the four-cell double suspension $X=P^4(p^r)\wedge W_p$,
$\mathrm{id}_X$ has order $p^r$. For each integer $a\geq1$ there
are infinitely many $k$ for which both
\[
    \pi_k(X) \quad\text{and}\quad
    \frac{\pi_k(X)}{E\pi_{k-1}(P^3(p^r)\wedge W_p)}
\]
contain an element of order $p^a$.
\end{theorem}

Taking $a=r+2$ gives $p^{r+1}\pi_k(X)\ne0$ for infinitely many $k$.
In fact, no positive power map on $\Omega^2 X$ is null homotopic.
For $h\geq1$ choose $a$ with $p^a\nmid h$. The $h$th power map
induces multiplication by $h$ on $\pi_{k-2}(\Omega^2 X)\cong\pi_k(X)$
and hence acts nontrivially in infinitely many degrees.

\begin{example}\label{ex:planes}
In Theorem~\ref{thm:main} we may replace $W_p$ in both smash
products by the corresponding projective plane below.
\[
  \renewcommand{\arraystretch}{1.14}
  \begin{array}{ccl}
  p & X & \text{Range}\\ \hline
  2 & P^4(2^r)\wedge\CP^2 & r\geq16\\
  3 & P^4(3^r)\wedge\mathbb HP^2 & r\geq11\\
  5 & P^4(5^r)\wedge\mathbb OP^2 & r\geq9
  \end{array}
\]
\end{example}

At the prime two, Ionin, Kuzminskiy, Mikhailov and Semidetnov
\cite{IKMS} and Huang, Wu and Yang \cite{HWY} independently
obtained counterexamples using $\mathbb HP^2$. Both calculations give
\[
         \exp\pi_{102}(P^{21}(2^2)\wedge\mathbb HP^2)=2^4,
\]
where $\exp G$ denotes the exponent of a group $G$.
For $r\geq2$ and $X=P^9(2^r)\wedge\mathbb HP^2$, Huang, Wu and
Yang \cite[Theorem~1.3]{HWY} proved that $\mathrm{id}_X$ has order
$2^r$ and $\exp\pi_{54}(X)=2^{r+2}$. In Remark~\ref{rem:two}
we give infinitely many $k$ for which $\Z/2^{r+2}$ is a direct
summand of $\pi_k(X)$. Combining $P^9(2^r)\wedge\mathbb HP^2$ at two
with $P^4(p^r)\wedge W_p$ at odd primes gives counterexamples at
every prime for each $r\geq11$.

\subsection*{Method of proof}
In our work on Moore's conjecture \cite[Theorem~1.1]{HLWY} we
proved that the homotopy groups of $P^4(p^r)\wedge W_p$ have
unbounded exponents. In Section~\ref{sec:proof} we show that
smashing $P^4(p^r)$ with $W_p$ preserves the order of
$\mathrm{id}_{P^4(p^r)}$. Since $p^r$ kills the image of $E$,
the orders in the cokernel of $E$ are unbounded as well.
In Section~\ref{sec:cp} we split off $P^3(p^r)\wedge W_p$ from
$P^{2p-1}(p^r)\wedge\CP^p$ before applying $E$. We thus obtain
counterexamples $P^{2p}(p^r)\wedge\CP^p$ (Corollary~\ref{cor:cp}).

\bigskip
\noindent\begin{minipage}{\linewidth}
\noindent{\bf Acknowledgements.}
Ruizhi Huang was supported in part by the National Natural Science Foundation of China (Grant nos. 12331003 and 12288201) and the National Key R\&D Program of China (No. 2021YFA1002300).

\bigskip
\noindent{\bf Use of artificial intelligence.}
The authors used generative AI tools to assist in developing mathematical results and proofs and in drafting the manuscript. They take full responsibility for its content and final form.
\end{minipage}

\section{Proof of Theorem~\ref{thm:main}}\label{sec:proof}

\begin{lemma}\label{lem:order}
Let $m\geq4$ and suppose that $p^r$ is odd or divisible by $4$.
Let $Y$ be a $(b-1)$-connected CW complex with $b\geq1$ and
$\widetilde H_b(Y;\Z)\cong\Z$. For $X=P^m(p^r)\wedge Y$,
$\mathrm{id}_X$ has order $p^r$. If $k\geq3$ and $\pi_k(X)$ is
finite, then there is a monomorphism
\[
       p^r\pi_k(X)\longrightarrow
       \frac{\pi_k(X)}{E\pi_{k-1}(P^{m-1}(p^r)\wedge Y)} .
\]
\end{lemma}

\begin{proof}
By Neisendorfer's theorem on homotopy with coefficients
\cite[Theorem~2.2]{Ne13}, $p^r\mathrm{id}_{P^m(p^r)}=0$.
Pinching the suspension coordinate of $P^m(p^r)$ gives
\[
   p^r\mathrm{id}_X=(p^r\mathrm{id}_{P^m(p^r)})\wedge
   \mathrm{id}_Y=0
\]
as in \cite[Lemma~3.1]{Ba60}. The action on
$\widetilde H_{m+b-1}(X;\Z)\cong\Z/p^r$ detects order $p^r$.

Since $p^r$ kills the image of $E$, multiplication by $p^r$
induces a surjection $\operatorname{coker} E\to p^r\pi_k(X)$.
Dualize into $\Q/\Z$ and use the noncanonical self-duality of
finite abelian groups.
\end{proof}

\begin{proof}[Proof of Theorem~\ref{thm:main} and Example~\ref{ex:planes}]
For $p=2,3$ we may take the complex and quaternionic Hopf line
bundles, respectively. For $p=5$ we also consider $\mathbb OP^2$
in place of $W_5$. In each case Lemma~\ref{lem:order} with $b=d$
gives the order of $\mathrm{id}_X$. The only nonzero reduced integral
homology groups of $X$ are $\Z/p^r$ in degrees $d+3$ and $2d+3$.
Since $X$ is simply connected, each $\pi_k(X)$ is a finite
$p$-group by Serre's theorem \cite[Theorem~1.7]{SS}.

By \cite[Theorem~1.1 and Example~1.3]{HLWY} the exponents of
$\pi_k(X)$ are unbounded. Hence for each $a\geq1$ there are
infinitely many $k$ with an element $x\in\pi_k(X)$ of order
$p^{r+a}$. Both $p^rx$ and its image under the monomorphism in
Lemma~\ref{lem:order} have order $p^a$.
\end{proof}

\begin{remark}\label{rem:two}
Let $r\geq2$ and $X=P^9(2^r)\wedge\mathbb HP^2$.
Write $[z^i]$ for the coefficient of $z^i$.
By \cite[Theorem~1.4]{HWY}, for $D>11$ with $D\equiv23\pmod{32}$
the multiplicity of $\Z/2^{r+2}$ as a direct summand of
$\pi_{4D+10}(X)$ is at least
\[
    [z^{D-11}]\frac{1}{1-z^{26}-z^{27}}
   =\sum_{\substack{s,t\geq0\\26s+27t=D-11}}\binom{s+t}{s}.
\]
For $D=119+160j$, $j\geq0$, we have $D-11=26(2j)+27(4+4j)$.
Thus for $k=486+640j$ we obtain at least $\binom{4+6j}{2j}$
such summands in $\pi_k(X)$. Since $\pi_k(X)$ is a finite
$2$-group \cite[Theorem~1.7]{SS}, Lemma~\ref{lem:order} gives
a monomorphism
\[
 (\Z/2^2)^{\oplus\binom{4+6j}{2j}}\longrightarrow
 \frac{\pi_k(X)}{E\pi_{k-1}(P^8(2^r)\wedge\mathbb HP^2)} .
\]
\end{remark}

\section{Complex projective spaces}\label{sec:cp}

For odd $p$, Mimura, Nishida and Toda
\cite[Corollary~9.5(2)]{MNT} gave a $p$-local splitting of $\Sigma\CP^p$.
We identify the summand containing the bottom cell after further
suspension and obtain an integral splitting by smashing with $P^2(p^r)$.

\begin{proposition}\label{prop:split}
For every prime $p$ and $r\geq1$ there is a homotopy equivalence
\[
 P^{2p-1}(p^r)\wedge\CP^p\simeq
 (P^3(p^r)\wedge W_p)\vee
 \bigvee_{j=2}^{p-1}P^{2p+2j-1}(p^r).
\]
\end{proposition}

\begin{proof}
At $p=2$ we have $W_2\simeq\CP^2$. Let $p$ be odd and work
first at $p$. For $2\leq j\leq p$ the attaching map of the
$(d-1+2j)$-cell of $\Sigma^{d-1}\CP^p$ lies in
$\pi_{d-2+2j}(\Sigma^{d-1}\CP^{j-1})$. Since $d-2+2j\leq2d$ and
$\Sigma^{d-1}\CP^{j-1}$ is $d$-connected, we are in the stable
range \cite[Corollary~4.24]{Ha02}.

If $\Sigma^{d-1}\CP^{j-1}$ splits as a wedge of spheres, the
projections onto $S^{d-1+2i}$ for $1\leq i<j$ therefore determine
the attaching map. The corresponding stable stems have degrees
$2(j-i)-1$. By Serre's calculation
\cite[Chapter~IV, Proposition~11]{Serre},
\cite[Theorems~1.21 and~1.28]{SS}, the positive stems below $d-1$
vanish at $p$ and the stem $d-1$ is $\Z/p$. Since $2(j-i)-1=d-1$
only for $(j,i)=(p,1)$, induction splits $\Sigma^{d-1}\CP^{p-1}$
as a wedge of spheres. The top cell of $\Sigma^{d-1}\CP^p$ thus
attaches to $S^{d+1}$.

For a generator $x\in H^2(\CP^p;\mathbb F_p)$ we have
$\mathcal P^1x=x^p\ne0$ \cite[Section~4.L]{Ha02}. By stability
of the first Steenrod reduced power the component in $S^{d+1}$
is nonzero. For the mod $p$ Thom class $u$ of $\xi_p$, the
splitting principle and the Newton identities give
\[
 \mathcal P^1u=(-1)^{p-2}(p-1)u c_{p-1}(\xi_p)
\]
with mod $p$ coefficients \cite[Section~2.1]{HLWY}.
By Bott integrality \cite[Theorem~3.1]{NT}, the integral class
$c_{p-1}(\xi_p)$ is $\pm(p-2)!$ times a generator of $H^d(S^d;\Z)$.
Thus $\mathcal P^1u\ne0$, so the attaching map of $\Sigma W_p$ is
also nonzero.

Since $\pi_{2d}(S^{d+1})_{(p)}\cong\Z/p$, the two nonzero
attaching maps to $S^{d+1}$ differ by precomposition with a map
of degree prime to $p$. Hence
\[
       \Sigma^{d-1}\CP^p\simeq_{(p)}
       \Sigma W_p\vee\bigvee_{j=2}^{p-1}S^{d-1+2j}.
\]
Smashing with $P^2(p^r)$ preserves $p$-local equivalences by the
K\"unneth theorem. Both smash products are simply connected with
finite $p$-primary reduced integral homology, so both are already
$p$-local \cite[Theorem~1.23]{SS}. The equivalence holds integrally.
\end{proof}

\begin{corollary}\label{cor:cp}
Let $p,r$ be as in Theorem~\ref{thm:main}. For
$X=P^{2p}(p^r)\wedge\CP^p$, $\mathrm{id}_X$ has order $p^r$.
For each $a\geq1$ there are infinitely many $k$ for which both
$\pi_k(X)$ and $\pi_k(X)/E\pi_{k-1}(P^{2p-1}(p^r)\wedge\CP^p)$
contain an element of order $p^a$.
\end{corollary}

\begin{proof}
Apply Lemma~\ref{lem:order} with $m=2p$, $Y=\CP^p$ and $b=2$.
Let $s$ and $t$ be the inclusion and retraction of the first
summand in Proposition~\ref{prop:split}. Since
$t\circ s\simeq\mathrm{id}_{P^3(p^r)\wedge W_p}$, $(\Sigma t)_*$
is a left inverse of $(\Sigma s)_*$ on homotopy groups. By
naturality of $E$, both homomorphisms preserve the images of $E$,
so the splitting passes to the cokernels. Now apply
Theorem~\ref{thm:main}.
\end{proof}

\end{document}